\documentclass[12pt]{article}

\usepackage{latexsym, amssymb,amsmath,amscd, amsfonts, amsthm, ifpdf, fancybox,float,  geometry, epsfig, graphicx, color, colordvi, setspace,caption,subcaption,indentfirst,soul}
\usepackage{tikz}

\allowdisplaybreaks[4]
\newtheorem{thm}{Theorem}[section]

\newtheorem{lem}[thm]{Lemma}
\newtheorem{core}[thm]{Corollary}

\numberwithin{equation}{section}

	\def\ou{{\rm ou}}
    
    \def\VO{{\rm VO}}
\begin{document}
\begin{center}
	
	{\Large \bf Rank Inequalities for Odd Strongly Unimodal Sequences}
\end{center}

\begin{center}
	{  Wenxia Qu}$^{1}$  and
	{Wenston J.T. Zang}$^{2}$ \vskip 2mm
	
    	$^{1,2}$ School of Mathematics and Statistics, Northwestern Polytechnical University, Xi'an 710072, P.R. China\\[6pt]
	$^{1,2}$ MOE Key Laboratory for Complexity Science in Aerospace, Northwestern Polytechnical University, Xi'an 710072, P.R. China\\[6pt]
	$^{1,2}$ Xi'an-Budapest Joint Research Center for Combinatorics, Northwestern Polytechnical University, Xi'an 710072, P.R. China\\[6pt]
	\vskip 2mm
	
	$^1$quwenxia0710@mail.nwpu.edu.cn, $^2$zang@nwpu.edu.cn
\end{center}

\vskip 6mm \noindent {\bf Abstract.}  In this paper, we study rank inequalities for odd strongly unimodal sequences. We first give a new combinatorial interpretation for the number $\ou^*(m,n)$ of odd strongly unimodal sequences of weight $n$ and rank $m$.  Based on this interpretation, we refine a monotonicity result of Zhou by proving
\[
     \ou^*(m+1,n+1)\le \ou^*(m,n),
\]
and, for $m\ge1$,
\[\ou^*(m,n)\le \ou^*(m-1,n+1),
\]
together with explicit strictness conditions. We derive an asymptotic formula for $\mathrm{ou}^*(m,n)$ when $m$ is fixed and $n\to\infty$. Finally, we give a proof of Zhou’s inequalities for odd unimodal sequences and odd concave compositions, and confirm his suspicion that these inequalities are strict whenever the corresponding counting functions are nonzero.


\section{Introduction}
A sequence $(a_1, a_2, \ldots, a_{m})$ of positive
integers is a {\it unimodal sequence} of $n$ if it satisfies 
    \begin{equation}\label{eq-suni} 
    a_1\le \cdots \le a_{k-1}\le a_k\ge a_{k+1}\ge \cdots \ge a_m,
	\end{equation}
    and
	\begin{equation*}
		\sum_{i=1}^{m}a_{i}=n.
	\end{equation*}
A sequence is a {\it strongly unimodal sequence} if all the ``$\le$" and ``$\ge$" in \eqref{eq-suni} are replaced by ``$<$" and ``$>$". Bringmann and Lovejoy \cite{BL2025odd} first defined an {\it odd unimodal sequence} and an {\it odd strongly unimodal sequence} as a unimodal sequence and a strongly unimodal sequence, respectively, in which all entries are odd. Let $\ou(n)$ (resp. $\ou^*(n)$) denote the number of odd unimodal sequences (resp. odd strongly unimodal sequences) of weight $n$. They gave the asymptotic main terms of $\ou(n)$ and $\ou^*(n)$ and congruences modulo $4$ for the number of odd strongly unimodal sequences of weight $n$. 
       \begin{thm}[{\cite[Theorems 1.3 and 1.4]{BL2025odd}}]
           We have, as $n\rightarrow \infty$,
           \[
            \ou(n)\sim \frac{e^{\pi \sqrt{\frac{2n}{3}}}}{2^{\frac{13}{4}}3^{\frac{1}{4}}n^{\frac{3}{4}}}
           \]
           and 
           \[
            \ou^*(n)\sim \frac{e^{\pi \sqrt{\frac{n}{3}}}}{2^{\frac{5}{2}}3^{\frac{1}{4}}n^{\frac{3}{4}}}.
           \]
       \end{thm}

       \begin{thm}[{\cite[Theorem 1.5]{BL2025odd}}]
           	Let $\ell\ge5$ be prime. If $\ell\equiv7,13\pmod{24}$ and $(\frac{3j}{\ell})=-1$, or if $\ell\not\equiv7,13\pmod{24}$ and $\ell\nmid j$, then we have:
	\begin{enumerate}
		\item If $j$ is odd, then
		\[
			\ou^*\left(4\ell^2n+2j\ell+\left(\tfrac{8\ell^2+1}{3}\right)\right) \equiv 0\pmod4.
		\]

		\item If $j$ is even, then
		\begin{equation*}
			\ou^*\left(4\ell^2n+2j\ell+\left(\tfrac{2\ell^2+1}{3}\right)\right) \equiv 0\pmod4.
		\end{equation*}
	\end{enumerate} 
       \end{thm}
       Recall that the {\it rank of a unimodal sequence} is defined as the number of parts of the sequence to the right of the peak minus the number of parts to the left. If the maximum occurs more than once, we distinguish one of the maximal terms as the peak. Different choices of the peak are counted as distinct unimodal sequences. Hence the rank of \eqref{eq-suni} equals $m-2k+1$. Much work has been done on the study of the rank of strongly unimodal sequences. Let $u(m, n)$ denote the number of strongly unimodal sequences of weight $n$ and rank $m$. Bryson, Ono, Pitman and Rhoades \cite{Bryson2012Unimodal} gave the generating function of $u(m, n)$. In \cite{Bringmann2019peak}, Bringmann, Jennings-Shaffer, Mahlburg and Rhoades noticed that $\{u(m, n)\}_{m=-\infty}^{\infty}$ appears to be unimodal, and they posed a conjecture on the strong log-concavity of $u(m, n)$. Zang \cite{Zang2024unimodality} gave a proof of the unimodality of $u(m,n)$ and a combinatorial interpretation in terms of the rank and rank-set of integer partitions. 

      In this paper, we mainly study the number of odd strongly unimodal sequences of weight $n$ and rank $m$. In \cite{BL2025odd}, Bringmann and Lovejoy use $\ou(m,n)$ (resp. $\ou^*(m,n)$) to denote the number of odd unimodal sequences (resp. odd strongly unimodal sequences) of weight $n$ and rank $m$, and give the generating functions of $\ou(m,n)$ and $\ou^*(m,n)$. Our first main result is to give a new combinatorial interpretation of $\ou^*(m,n)$ in terms of restricted partitions.  

    Recall that a partition of $n$ is a non-increasing sequence of positive integers $\lambda=(\lambda_1,\ldots,\lambda_{\ell(\lambda)})$ satisfying $\sum_{i=1}^{\ell(\lambda)}\lambda_i=n$. The rank of an ordinary partition was introduced by Dyson \cite{dyson} as the largest part minus the number of parts. We use $S_{m,n}$ to denote the set of partitions $\lambda$ of $n$ such that each of $1,\ldots,m+1$ appears as a part and the rank of $\lambda$ is at most $m$, and let $s(m,n)$ denote the cardinality of $S_{m,n}$. The first main result of this paper is the following combinatorial interpretation of $\ou^*(m,n)$.
\begin{thm}\label{thm-oddunitosmn}
		For any nonnegative integers $m,n$, we have 
		\begin{equation}
			\ou^*(m,n)=\begin{cases}
            s(m,\frac{n+m+1}{2}),&\text{if } m\not \equiv n\pmod{2},\\
            0,& \text{if } m\equiv n \pmod{2}.
            \end{cases}
		\end{equation}
        Equivalently, when $m\not\equiv n\pmod2$, $\ou^*(m,n)$ is the number of partitions $\lambda$ of $\frac{n+m+1}{2}$ whose rank does not exceed $m$ and in which $1, \ldots, m+1$ all appear as parts.
			\end{thm}
As a corollary, we obtain the following asymptotic result for $\ou^*(m,n)$.
\begin{core}\label{cor-asy}
    For fixed $m$, if $m\not \equiv n\pmod{2}$ and $n\rightarrow\infty$, then
    \begin{equation}
        \ou^*(m,n) \sim \frac{e^{\pi \sqrt{\frac{n}{3}}}}{4\sqrt{3}n} \sim \frac{1}{2}p(\lfloor\frac{n}{2}\rfloor).
    \end{equation}
\end{core}

    In \cite{Zhou}, Zhou proved the following result for $\ou^*(m,n)$.
    \begin{thm}[{\cite[Theorem 4.5]{Zhou}}]\label{thm-zhou}
        For all integers $m,n\ge 0$, we have
        \begin{equation*}
            \ou^*(m,n)>\ou^*(m+2,n),
        \end{equation*}
        provided $\ou^*(m,n)\ne 0$.
    \end{thm}    
    Our second main result is the following refinement of Theorem \ref{thm-zhou}.
\begin{thm}\label{thm-main}
    For any nonnegative integers $m,n$, we have 
\begin{equation}\label{eq-main-ineq}
    \ou^*(m+1,n+1)\le \ou^*(m,n).
\end{equation}
For $m\ge1$, we also have
\begin{equation}\label{eq-main-ineq2}
    \ou^*(m,n)\le \ou^*(m-1,n+1).
\end{equation}
The inequality in \eqref{eq-main-ineq} is strict for $n\ge (m+1)^2$ and $n\not \equiv m \pmod{2}$, except for $n=3,7,11,15$ when $m=0$. The inequality in \eqref{eq-main-ineq2} is strict for $m\ge 1$, $n\ge m^2-1$, and $n \not \equiv m \pmod{2}$. 
\end{thm}

Finally, let $\VO(m,n)$ denote the number of odd concave compositions of weight $n$ and rank $m$. More precisely, $\VO(m,n)$ denotes the number of sequences $(b_1, b_2, \ldots, b_{t})$ satisfying
\begin{equation}\label{eq-concave} 
    b_1\ge \cdots \ge b_{k-1}\ge b_k\le b_{k+1}\le \cdots \le b_t,
	\end{equation}
where all $b_i$ are odd, $\sum_{i=1}^{t}b_{i}=n$, and $t-2k+1=m$.

In \cite{Zhou}, Zhou also gave the following monotonicity results for odd unimodal sequences and odd concave compositions.
\begin{thm}[{\cite[Theorem 4.4]{Zhou}}]\label{thm-zhou-voxo}
    We have
    \begin{equation}\label{eq-zhou-voxo}
        \VO(m,n)\ge \VO(m+2,n) \text{ and }\ou(m,n)\ge \ou(m+2,n),
    \end{equation}
    for all integers $m,n\ge 0$.
\end{thm}
Here $\ou(m,n)$ denotes the number of odd unimodal sequences of weight $n$ and rank $m$. Based on numerical computations for $n\le 50$, Zhou further suggested that the inequalities in \eqref{eq-zhou-voxo} are strict whenever the corresponding left-hand side is nonzero. In this paper, we give a combinatorial proof of Theorem \ref{thm-zhou-voxo}. Moreover, we confirm his suspicion in the following two theorems.
\begin{thm}\label{thm-xostrict}
    For all integers $m,n\ge 0$, we have 
    \begin{equation}\label{eq-thmxostrict}
        \ou(m,n)>\ou(m+2,n), \qquad \text{provided } \ou(m,n)\ne 0.
    \end{equation}
\end{thm}

\begin{thm}\label{thm-vostrict}
    For all integers $m,n\ge 0$, we have 
    \begin{equation} \label{eq-thmvostrict}
        \VO(m,n)>\VO(m+2,n),  \qquad \text{provided } \VO(m,n)\ne 0.
     \end{equation}
\end{thm}

The proofs of Theorems \ref{thm-xostrict} and \ref{thm-vostrict} relate to the inequality for $\#\mathcal{B}_S(m,N)$, where $\mathcal{B}_S(m,N)$ denotes the set of partition pairs $(\alpha,\beta)$ such that all parts of $\alpha$ and $\beta$ belong to $S$, $\ell(\alpha)-\ell(\beta)=m$, and $|\alpha|+|\beta|=N$. We establish the following inequality.

\begin{thm}\label{thm-mathcalBS}
For all integers $m,N\ge0$ and any subset $S$ of the positive integers, we have
\begin{equation}\label{eq-BSMNBSM+2N}
\#\mathcal{B}_S(m,N)\ge \#\mathcal{B}_S(m+2,N).
\end{equation}
\end{thm}

This paper is organized as follows. In Section \ref{sec-proofoddunitosmn}, we prove Theorem \ref{thm-oddunitosmn} using elementary $q$-series techniques based on generating functions. To prove Theorem \ref{thm-main}, we equivalently prove $s(m+1,n+1)\le s(m,n)$ for $m,n\ge 0$ and $s(m,n)\le s(m-1,n)$ for $m\ge 1$ and $n\ge 0$ in Section \ref{sec-proofmainthm}. The proof of Corollary \ref{cor-asy} is also given in Section \ref{sec-proofmainthm}.  We show Theorem \ref{thm-mathcalBS} in Section \ref{sec-mathcalBS}. Finally, we use Theorem \ref{thm-mathcalBS} to prove Theorem \ref{thm-xostrict} in Section \ref{sec-xo} and Theorem \ref{thm-vostrict} in Section \ref{sec-VO}.

    \section{Proof of Theorem \ref{thm-oddunitosmn}}\label{sec-proofoddunitosmn}
    In this section, we prove Theorem \ref{thm-oddunitosmn}. Throughout the paper, we use $\ell(\lambda)$ to denote the length of a partition $\lambda$ and let $\lambda'=(\lambda_1',\ldots,\lambda_{\lambda_1}')$ be the conjugate of the partition $\lambda$, where
     \[
    \lambda_i'=\#\{j:1\le j\le \ell(\lambda),\lambda_j\ge i\}.  
     \]
     Let $r(\lambda)$ denote the rank of a partition $\lambda$, that is, $r(\lambda)=\lambda_1-\ell(\lambda)$. 
     Moreover, for convenience, we also write a partition $\lambda$ of $n$ as $(1^{f_1(\lambda)}, 2^{f_2(\lambda)},\ldots,n^{f_{n}(\lambda)})$, where $f_i(\lambda)$ denotes the number of appearances of $i$ in $\lambda$. We may omit the term $i^0$ when $f_i(\lambda)=0$ and write $i^1$ as $i$ for short when $f_i(\lambda)=1$. Given two partitions $\lambda,\mu$, let $\lambda\cup \mu$ be the union of $\lambda$ and $\mu$. If $f_i(\lambda)\ge f_i(\mu)$ for every $i\ge1$, let $\lambda\setminus \mu$ be the difference of $\lambda$ and $\mu$, that is,
\[
f_i(\lambda\cup\mu)=f_i(\lambda)+f_i(\mu),\qquad
f_i(\lambda\setminus\mu)=f_i(\lambda)-f_i(\mu)
\]
for any $i$.

    {\noindent \it Proof of Theorem \ref{thm-oddunitosmn}.} On the one hand, recall that the generating function of $\ou^*(m,n)$ was given by Bringmann and Lovejoy \cite[Theorem 1.2]{BL2025odd}:
    \begin{equation}\label{eq-gfofou*mn}
        \sum_{n\ge 0}\sum_{m=-\infty}^{\infty}\ou^*(m,n)z^mq^n=\sum_{n\ge 0}(-z^{-1}q;q^2)_n(-zq;q^2)_{n}q^{2n+1}.
    \end{equation}
    Here we adopt the standard $q$-series notation
	\[
	(a;q)_n=\prod_{i=1}^{n}(1-aq^{i-1}),\quad
	(a;q)_\infty=\prod_{i=1}^{\infty}(1-aq^{i-1})\quad\text{and}\quad
	{n\brack m}_{q}=\frac{(q;q)_{n}}{(q;q)_{m}(q;q)_{n-m}}.
	\]

	We also need the following identity given in \cite[Theorem 3.3]{Andrewsbook}:
    \begin{equation}\label{eq-thm3.3}
        (z;q)_N=\sum_{j=0}^{N}{N\brack j}_q(-1)^jz^jq^{j(j-1)/2}.
    \end{equation}
    Replacing $z$ by $-z^{-1}q$ and $q$ by $q^2$, and then replacing $z$ by $-zq$ and $q$ by $q^2$, respectively, in \eqref{eq-thm3.3}, we obtain
	\begin{equation}
		(-z^{-1}q;q^2)_{r}=\sum_{s=0}^{r}q^{s^2}z^{-s}{r\brack s}_{q^2},\qquad
        (-zq;q^2)_{r}=\sum_{t=0}^{r}q^{t^2}z^{t}{r\brack t}_{q^2}.
	\end{equation}
	Together with \eqref{eq-gfofou*mn}, this gives
	\begin{equation}\label{eq-gfofou*mn2}
	\sum_{n=0}^{\infty}\sum_{m=-\infty}^{\infty}\ou^*(m,n)z^mq^n=\sum_{r\ge 0}\sum_{s=0}^{r}\sum_{t=0}^{r}q^{s^2+t^2+2r+1}z^{t-s}{r\brack s}_{q^2}{r\brack t}_{q^2}.
	\end{equation}
	Comparing the coefficients of $z^m$ on both sides of \eqref{eq-gfofou*mn2} for $m\ge 0$, we have
    \begin{equation}\label{eq-gfofou*mn3}
        \sum_{n\ge 0}\ou^*(m,n)q^n=\sum_{r\ge m}\sum_{s=0}^{r-m}{r\brack s}_{q^2}{r\brack s+m}_{q^2}q^{s^2+(s+m)^2+2r+1}.
    \end{equation}
    Since
    \[
    s^2+(s+m)^2+2r+1\equiv m+1\pmod 2,
    \]
    \eqref{eq-gfofou*mn3} immediately gives $\ou^*(m,n)=0$ when $m\equiv n\pmod 2$. We therefore assume $m\not\equiv n\pmod 2$ in the remainder of the proof.

    Multiplying both sides of \eqref{eq-gfofou*mn3} by $q^{m+1}$, we get
	\begin{align}
		\sum_{n=0}^{\infty}\ou^{*}(m,n)q^{n+m+1}
        =&\sum_{r=m}^{\infty}\sum_{s=0}^{r-m}{r\brack s}_{q^2}{r\brack s+m}_{q^2}
        q^{2s(s+m)+m^2+m+2r+2}.\label{eq-0322}
	\end{align}
Replacing $q^2$ by $q$ in \eqref{eq-0322}, we have
\begin{equation}\label{eq-forthm1-1}
    \sum_{n=0}^{\infty}\ou^{*}(m,n)q^{\frac{n+m+1}{2}}
    =\sum_{r=m}^{\infty}\sum_{s=0}^{r-m}{r\brack s}_{q}{r\brack s+m}_{q}
    q^{s(s+m)+\binom{m+1}{2}+r+1}.
\end{equation}

    On the other hand, we proceed to calculate the generating function of $s(m,n)$. For any $\lambda\in S_{m,n}$, let the $s\times(s+m+1)$ rectangle be the $m+1$-Durfee rectangle of $\lambda$, and set $r=\ell(\lambda)-1$, where $\ell(\lambda)$ denotes the length of $\lambda$. From the definition of $S_{m,n}$, we know that
    \[
    \lambda_1=r(\lambda)+\ell(\lambda)\le m+\ell(\lambda)=m+r+1,
    \]
    and that $1,\ldots,m+1$ all appear as parts of $\lambda$.

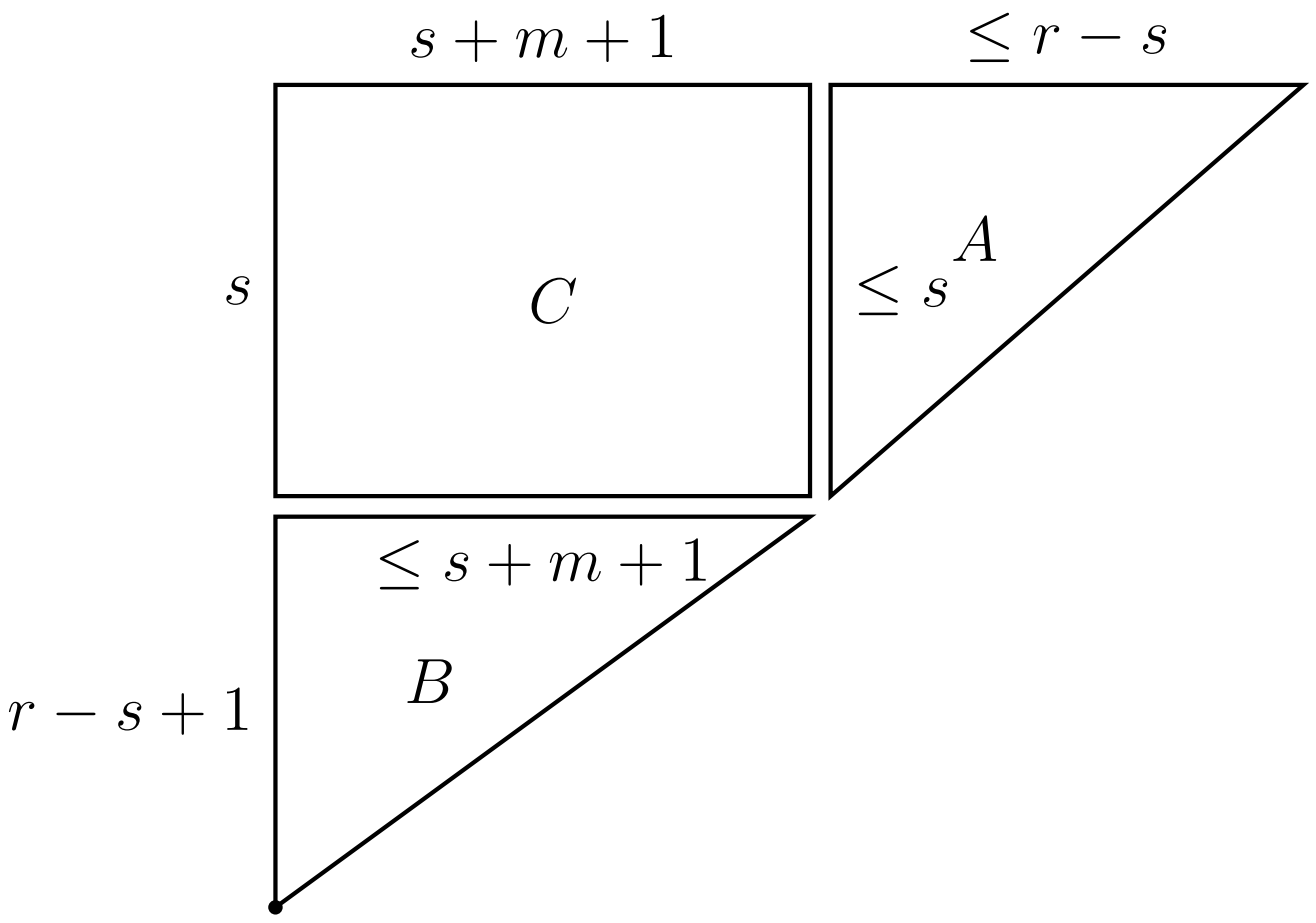
\begin{figure}
		\centering
		\begin{tikzpicture}[scale=0.68]
			\draw[thick] (0,0)--node[midway, above]{$s+m+1$}(5.2,0)--(5.2,-4)--(0,-4)--node[midway,left]{$s$}cycle;
			\draw[thick] (5.4,0)--node[midway, above]{$\le r-s$}(10,0)--(5.4,-4)--node[midway,right]{$\le s$}cycle;
			\draw[thick] (0,-4.2)--node[midway, below]{$\le s+m+1$}(5.2,-4.2)--(0,-8)--node[midway,left]{$r-s+1$}cycle;
            \fill (0,-8) circle (2pt);
            \node[] at (6.8, -1.5) {$A$};
            \node[] at (1.5, -5.8) {$B$};
            \node[] at (2.7, -2.1) {$C$};
		\end{tikzpicture}
		\caption{$s\times(s+m+1)$ Durfee rectangle decomposition}
		\label{fig-DR}
	\end{figure}

We divide the partition $\lambda$ into three partitions, as shown in Figure \ref{fig-DR}. 
\begin{itemize}
    \item Partition $A$ is the partition to the right of the $m+1$-Durfee rectangle of $\lambda$. More precisely,
    \[
    A=(\lambda_1-s-m-1,\lambda_2-s-m-1,\ldots,\lambda_s-s-m-1).
    \]
    Since $\lambda_1\ge \lambda_2\ge \cdots\ge\lambda_{s}\ge s+m+1$ and $\lambda_1\le m+\ell(\lambda)=m+r+1$, we know that $A$ is a partition with at most $s$ parts and all parts at most $r-s$. Thus, by \cite[Theorem 3.1]{Andrewsbook}, the generating function of partition $A$ is ${r\brack s}_q$.
    \item Partition $B$ is the partition below the $m+1$-Durfee rectangle, with exactly $r-s+1$ parts, and it contains the parts $1,\ldots,m+1$. By removing one copy of each of the parts $1,\ldots,m+1$, we obtain a partition
    \[
    B'=(\mu_1,\mu_2,\ldots,\mu_{r-s-m})
    \]
    with exactly $r-s-m$ parts and all parts at most $s+m+1$. Let
    \[
    B''=(\mu_1-1,\mu_2-1,\ldots,\mu_{r-s-m}-1).
    \]
    Then $B''$ is a partition with at most $r-s-m$ parts and all parts not exceeding $s+m$. By \cite[Theorem 3.1]{Andrewsbook}, the generating function of partition $B''$ is ${r\brack s+m}_q$. Thus the generating function of $B$ is
    \[
    {r\brack s+m}_q q^{r-s-m+{m+2\choose2}}.
    \]
    \item Partition $C$ is the $s\times(s+m+1)$ rectangle. It is easy to see that the generating function of partition $C$ is $q^{s(s+m+1)}$.
\end{itemize}

 Thus, we deduce the generating function of $s(m,n)$ as follows:
  \begin{align}
        \sum_{n=0}^{\infty}s(m,n)q^{n}
        &=\sum_{r=m}^{\infty}\sum_{s=0}^{r-m}{r\brack s}_q{r\brack s+m}_q
        q^{r-s-m+{m+2\choose2}}q^{s(s+m+1)}\nonumber\\
    &=\sum_{r=m}^{\infty}\sum_{s=0}^{r-m}{r\brack s}_{q}{r\brack s+m}_{q}
    q^{s(s+m)+\binom{m+1}{2}+r+1}.\label{eq-forthm1-2}  
  \end{align}   

    Comparing the coefficient of $q^{\frac{n+m+1}{2}}$ in \eqref{eq-forthm1-1} with that in \eqref{eq-forthm1-2}, we obtain
    \[
    \ou^{*}(m,n)=s\left(m,\frac{n+m+1}{2}\right)
    \]
    whenever $m\not\equiv n\pmod2$. Together with the parity observation above, this completes the proof of Theorem \ref{thm-oddunitosmn}.

    \section{Proof of Theorem \ref{thm-main}}\label{sec-proofmainthm}

	In this section, we give a proof of Theorem \ref{thm-main}. Using Theorem \ref{thm-oddunitosmn}, the two inequalities in Theorem \ref{thm-main} reduce to Lemmas \ref{lem-ineq-m+1m} and \ref{lem-ineq-mm-1}, respectively. We first give a proof of Lemma \ref{lem-ineq-mm-1}. Then we show that Lemma \ref{lem-ineq-m+1m} holds when $m\ge 1$. The case $m=0$ for Lemma \ref{lem-ineq-m+1m} is more complicated. To complete the proof of Lemma \ref{lem-ineq-m+1m}, we recall the Frobenius representation and then consider three cases with the aid of this representation. After constructing three bijections, we finish the proof of Lemma \ref{lem-ineq-m+1m}.

     From Theorem \ref{thm-oddunitosmn}, we are led to the following two lemmas.
    \begin{lem}\label{lem-ineq-mm-1}
    For $m\ge 1$ and $n\ge 0$, we have 
       \begin{equation}\label{eq-s2}
        s(m,n)\le s(m-1,n),
    \end{equation}
    where the inequality is strict when $n\ge {m+1\choose 2}$.
    \end{lem}
    \begin{lem}\label{lem-ineq-m+1m}
        For $m\ge 0$ and $n\ge 0$, we have
        \begin{equation}\label{eq-s1}
        s(m+1,n+1)\le s(m,n).
    \end{equation}
    When $m=0$, the inequality is strict for $n=1,3,5,7$ and for all $n\ge 9$; when $m\ge 1$, the inequality is strict for all $n\ge {m+2\choose 2}$.
    \end{lem}

    {\noindent \it Proof of Lemma \ref{lem-ineq-mm-1}.} We construct an injection from $S_{m,n}$ to $S_{m-1,n}$ when $m\ge 1$. Given $\lambda\in S_{m,n}$, define
    \[
    \mu:=\sigma(\lambda)=\lambda\setminus\{m+1\}\cup\{m,1\},
    \]
    where multiplicities are understood when $m=1$. Since $\lambda$ contains the parts $1,\ldots,m+1$, the partition $\mu$ contains the parts $1,\ldots,m$. Moreover, $\ell(\mu)=\ell(\lambda)+1$ and the largest part of $\mu$ is at most $\lambda_1$, so
    \[
    r(\mu)\le \lambda_1-(\ell(\lambda)+1)=r(\lambda)-1\le m-1.
    \]
    Hence $\mu\in S_{m-1,n}$.

    Let $\mathcal{I}(\sigma)$ denote the image of $S_{m,n}$ under $\sigma$. For any $\mu\in\mathcal{I}(\sigma)$, the original partition is uniquely recovered by
    \[
    \lambda=\mu\setminus\{m,1\}\cup\{m+1\},
    \]
    again with multiplicities understood when $m=1$. Thus $\sigma$ is injective.

    It remains to prove strictness. Suppose first that $m\ge2$ and $n\ge {m+1\choose2}$. Set
    \[
    \nu=(m,m-1,\ldots,1,1^{\,n-{m+1\choose2}}).
    \]
    Then $\nu\in S_{m-1,n}$ and $f_m(\nu)=1$, whereas every partition in $\mathcal{I}(\sigma)$ has at least two parts equal to $m$. Hence
    \[
    \nu\in S_{m-1,n}\setminus\mathcal{I}(\sigma).
    \]
    When $m=1$, every partition in $\mathcal{I}(\sigma)$ has at least three parts equal to $1$. If $n=1$, take $\nu=(1)$. If $n\ge2$ is even, take
    \[
    \nu=(2^{(n-2)/2},1^2),
    \]
    while if $n\ge3$ is odd, take
    \[
    \nu=(2^{(n-1)/2},1).
    \]
    In each case $\nu\in S_{0,n}$ but $\nu\notin\mathcal{I}(\sigma)$. Therefore the inequality in \eqref{eq-s2} is strict for $n\ge {m+1\choose2}$.
    \qed

    The remaining part of this section is devoted to proving Lemma \ref{lem-ineq-m+1m}. We first consider the case $m\ge 1$.
    \begin{lem}\label{lem-mge1}
        For $m\ge 1$ and $n\ge 0$, we have
        \begin{equation}\label{eq-s1-1}
        s(m+1,n+1)\le s(m,n).
    \end{equation}
    Moreover, the inequality is strict for all $n\ge {m+2\choose 2}$.
    \end{lem}
  \begin{proof}
  Given $\lambda=(\lambda_1,\ldots,\lambda_{\ell(\lambda)}) \in S_{m+1,n+1}$, the parts $1,\ldots,m+2$ all appear in $\lambda$, $r(\lambda)\le m+1$, and $|\lambda|=n+1$. Define
	\begin{equation*}
	    \mu :=\tau(\lambda)=\lambda \setminus\{m+2\} \cup \{m,1\},
	\end{equation*}
    where multiplicities are understood when $m=1$. It is easy to see that $1,\ldots,m+1$ all appear in $\mu$. Moreover,
    \[
    r(\mu)\le \lambda_1-(\ell(\lambda)+1)\le m,
    \]
    and $|\mu|=n$. Hence $\mu\in S_{m,n}$. Let $\mathcal{I}_{m,n}$ denote the image of $S_{m+1,n+1}$ under $\tau$; then $\mathcal{I}_{m,n}\subseteq S_{m,n}$. 

	The inverse map on $\mathcal{I}_{m,n}$ can also be constructed easily. Given $\mu\in\mathcal{I}_{m,n}$, from the construction of $\tau$ we know that $\mu$ contains the added parts $m$ and $1$; in particular, if $m\ge2$, then $f_m(\mu)\ge2$ and $f_1(\mu)\ge2$, while if $m=1$, then $f_1(\mu)\ge3$. Define
	\begin{equation*}
		\lambda:=\xi(\mu)=\mu \setminus\{m,1\} \cup\{m+2\},
	\end{equation*}
    with multiplicities understood for $m=1$. It can be easily checked that $\xi(\mu)\in S_{m+1,n+1}$ and
    \[
    \xi(\tau(\lambda))=\lambda
    \]
    for every $\lambda\in S_{m+1,n+1}$. Thus $\tau$ is an injection from $S_{m+1,n+1}$ to $S_{m,n}$.

    We next prove strictness. Suppose first that $m\ge2$ and $n\ge {m+2\choose 2}$. Set
    \[
    \mu=(m+1,m,\ldots,1,1^{\,n-\binom{m+2}{2}}).
    \]
    Then $\mu\in S_{m,n}$ and $f_m(\mu)=1$, whereas every partition in $\mathcal{I}_{m,n}$ has $f_m\ge2$. Hence $\mu\notin\mathcal{I}_{m,n}$.

    When $m=1$ and $n\ge3$, every partition in $\mathcal{I}_{1,n}$ has at least three parts equal to $1$. If $n$ is odd, take
    \[
    \mu=(2^{(n-1)/2},1),
    \]
    and if $n$ is even, take
    \[
    \mu=(2^{(n-2)/2},1^2).
    \]
    In both cases $\mu\in S_{1,n}$ and $\mu\notin\mathcal{I}_{1,n}$. Therefore \eqref{eq-s1-1} is strict for all $n\ge {m+2\choose2}$.
\end{proof}

   The case $m=0$ is more complicated than the case $m\ge 1$. Let $\mathcal{N}(\le k,n)$ denote the set of partitions of $n$ with rank at most $k$, and let $N(\le k,n)$ denote its cardinality. For any $\lambda\in S_{1,n+1}$, the parts $1,2$ appear in $\lambda$, $|\lambda|=n+1$, and $r(\lambda)\le 1$. Let $\overline{\lambda}$ denote the partition obtained by removing one copy of each of the parts $1$ and $2$. Then
   \[
   r(\overline{\lambda})\le \lambda_1-(\ell(\lambda)-2)=r(\lambda)+2\le 3
   \]
   and
   \[
   |\overline{\lambda}|=|\lambda|-3=n-2.
   \]
   Thus $\overline{\lambda}\in \mathcal{N}(\le 3,n-2)$. Conversely, adding the parts $2$ and $1$ to any partition in $\mathcal{N}(\le3,n-2)$ produces a partition in $S_{1,n+1}$. Hence, whenever $n\ge2$, this operation gives a bijection between $S_{1,n+1}$ and $\mathcal{N}(\le3,n-2)$.

   Similarly, for any $\mu\in S_{0,n}$, let $\overline{\mu}$ denote the partition obtained by removing one part $1$. Since $r(\mu)\le0$ and $|\mu|=n$, we have
   \[
   r(\overline{\mu})\le1,\qquad |\overline{\mu}|=n-1.
   \]
   Conversely, adding one part $1$ gives the inverse map. Thus there is a bijection between $S_{0,n}$ and $\mathcal{N}(\le1,n-1)$. Consequently,
    \begin{equation}\label{lem-ABtos}
        N(\le 3,n-2)=s(1,n+1),\qquad N(\le 1,n-1)=s(0,n).
    \end{equation}
   The cases $n=0,1,2$ can be checked directly. For $n\ge3$, by \eqref{lem-ABtos}, it suffices to build an injection from $\mathcal{N}(\le 3, n-2)$ to $\mathcal{N}(\le 1, n-1)$. 

\begin{figure}
		\centering
		\begin{tikzpicture}[scale=.6][font=\footnotesize]
			\fill foreach \z [count=\y] in {6,5,4,4,3,3,1}
			{foreach \x in {1,...,\z} 
				{(\x,-\y) circle[radius=3pt]}};
				\draw[thick] (1,-1)--(4,-4);
				\draw[thick,-latex] (2,-1)--(7,-1);
				\node[] at (8,-1) {$\alpha_1$};
				\draw[thick,-latex] (3,-2)--(6,-2);
				\node[] at (7,-2) {$\alpha_2$};
				\draw[thick,-latex] (4,-3)--(5,-3);
				\node[] at (6,-3) {$\alpha_3$};
				\draw[thick,-latex] (4.3,-4)--(4.8,-4);
				\node[] at (5.5,-4) {$\alpha_4$};
				\draw[thick,-latex] (1,-2)--(1,-8);
				\node[] at (1,-9) {$\beta_1$};
				\draw[thick,-latex] (2,-3)--(2,-7);
				\node[] at (2,-8) {$\beta_2$};
				\draw[thick,-latex] (3,-4)--(3,-7);
				\node[] at (3,-8) {$\beta_3$};
				\draw[thick,-latex] (4,-4.3)--(4,-4.8);
				\node[] at (4,-5.8) {$\beta_4$};
		\end{tikzpicture}
		\caption{From an ordinary partition to its Frobenius symbol}
		\label{fig-Frobenius}
	\end{figure}
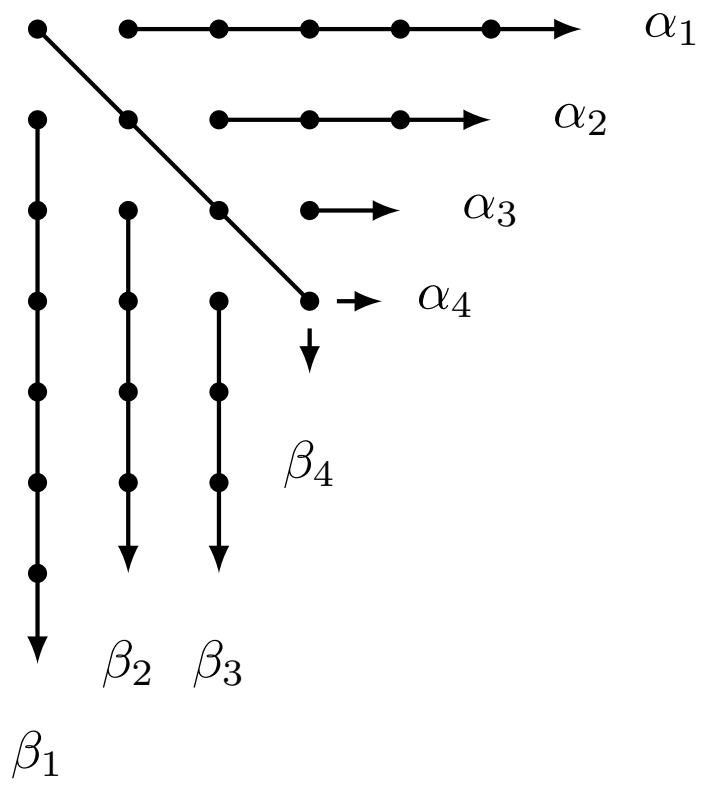

   The following part of this section mainly focuses on the construction of this injection. To this end, we use the Frobenius symbol to represent a partition. The Frobenius symbol (see \cite{Andrews1984generalizedF}) of a partition of $n$ is a two-rowed array of the form
	\begin{equation}\label{eq-F-symbol}
	\left(\begin{matrix}
		\alpha_1 & \alpha_2 & \cdots & \alpha_d\\
		\beta_1 & \beta_2 & \cdots & \beta_d
	\end{matrix}\right)_{d},
	\end{equation}
	where $\alpha=(\alpha_1, \alpha_2, \ldots, \alpha_d)$ and $\beta=(\beta_1, \beta_2, \ldots, \beta_d)$ are strictly decreasing sequences of nonnegative integers with $\alpha_d\ge 0$, $\beta_d\ge 0$, and
    \[
    \sum_{i=1}^{d}\alpha_{i}+\sum_{i=1}^{d}\beta_{i}+d=n.
    \]
    For example, the Frobenius symbol of the partition $\lambda=(6,5,4,4,3,3,1)$ is
    \begin{equation}\label{eq-F-symbol-ex}
	\left(\begin{matrix}
		5 & 3 & 1 & 0\\
		6 & 4 & 3 & 0
	\end{matrix}\right)_{4},
	\end{equation}
    as shown in Figure \ref{fig-Frobenius}. Under the Frobenius notation, the rank of a partition $\lambda$ equals $\alpha_1-\beta_1$. 
    Given $\overline{\lambda}\in \mathcal{N}(\le 3, n-2)$, write
    \begin{equation}\label{eq-overlinelambdaF}
	\overline{\lambda}=\left(\begin{matrix}
		\alpha_1 & \alpha_2 & \cdots & \alpha_d\\
		\beta_1 & \beta_2 & \cdots & \beta_d
	\end{matrix}\right)_{d}
	\end{equation}
    and let
    \[
    t=\min\{\alpha_i-\beta_i:1\le i\le d\}.
    \]
    Since $r({\overline{\lambda}})\le 3$, we have $\alpha_1-\beta_1\le 3$ and hence
    \[
    t\le \alpha_1-\beta_1\le 3.
    \]
    We also use $k$ to denote the smallest integer such that $\alpha_{k}-\beta_{k}=t$.

  Now we separate $\mathcal{N}(\le 3, n-2)$ into three disjoint subsets $\mathcal{N}^{i}(\le 3, n-2)$ ($1\le i\le 3$) as follows:
	\begin{itemize}
		\item[(1)] $\mathcal{N}^1(\le 3, n-2)=\{\overline{\lambda} \in \mathcal{N}(\le 3, n-2) : 1< t\le 3 \}$;
		\item[(2)] $\mathcal{N}^2(\le 3, n-2)=\{\overline{\lambda} \in \mathcal{N}(\le 3, n-2) : t\le 1 \text{ and } k=1\}$;
		\item[(3)] $\mathcal{N}^3(\le 3, n-2)=\{\overline{\lambda} \in \mathcal{N}(\le 3, n-2) : t\le 1 \text{ and } k\ge 2\}$.   
	\end{itemize}

    Similarly, given $\overline{\mu}\in \mathcal{N}(\le 1, n-1)$, write
    \begin{equation}\label{eq-overlinemuF}
    		\overline{\mu}=\left(\begin{matrix}
    			\delta_1 & \delta_2 & \cdots & \delta_{d'}\\
    			\gamma_1 & \gamma_2 & \cdots & \gamma_{d'}
    		\end{matrix}\right)_{d'}
    	\end{equation}
    and let
    \[
    t'=\min\{\delta_i-\gamma_i:1\le i\le d'\}.
    \]
    Since $r(\overline{\mu})\le 1$, we have $\delta_1-\gamma_1\le 1$ and hence
    \[
    t'\le \delta_1-\gamma_1\le 1.
    \]
    We also use $k'$ to denote the largest integer such that $\delta_{k'}-\gamma_{k'}=t'$. 

	Then we separate $\mathcal{N}(\le 1, n-1)$ into four disjoint subsets as follows:
	\begin{itemize}
		\item[(1)] $\mathcal{N}^1(\le 1, n-1)=\{\overline{\mu} \in \mathcal{N}(\le 1, n-1) : t'=0, k'\ge 2 \text{ and }\gamma_{k'}=0\}$;
		\item[(2)] $\mathcal{N}^2(\le 1, n-1)=\{\overline{\mu} \in \mathcal{N}(\le 1, n-1) : t'\le 0, k'=1 \text{ and }\gamma_{k'}>0\}$;
		\item[(3)] $\mathcal{N}^3(\le 1, n-1)=\{\overline{\mu} \in \mathcal{N}(\le 1, n-1) : t'\le 0, k'\ge 2 \text{ and } \gamma_{k'}>0\}$;
		\item[(4)] $\mathcal{N}^4(\le 1, n-1)=\{\overline{\mu} \in \mathcal{N}(\le 1, n-1) : t'=1\}\cup\{\overline{\mu} \in \mathcal{N}(\le 1, n-1) : t'=0, k'=1 \text{ and }\gamma_{k'}=0\}$.   
	\end{itemize}
    These four subsets form a disjoint partition of $\mathcal{N}(\le1,n-1)$. We proceed to build three bijections $\zeta_{i}$ ($1\le i\le 3$) between $\mathcal{N}^{i}(\le 3, n-2)$ and $\mathcal{N}^{i}(\le 1, n-1)$ in the following three lemmas. 

	\begin{lem}\label{lem-ab1}
		There is a bijection $\zeta_1$ between $\mathcal{N}^1(\le 3,n-2)$ and $\mathcal{N}^1(\le 1,n-1)$.
	\end{lem}
	\begin{proof}
		Given 
		\[
		\overline{\lambda}=\left(\begin{matrix}
			\alpha_1 & \alpha_2 & \cdots & \alpha_d\\
			\beta_1 & \beta_2 & \cdots & \beta_d
		\end{matrix}\right)_{d}\in \mathcal{N}^1(\le 3, n-2),
		\]
        by definition, we have
        \[
        t=\min\{\alpha_i-\beta_i:1\le i\le d\}\ge 2,
        \]
        which implies $\alpha_d\ge\alpha_d-\beta_d\ge 2$. Define
		\[
        \overline{\mu}=\zeta_1(\overline{\lambda}):=
        \left(\begin{matrix}
			\alpha_1-1 & \alpha_2-1 & \cdots & \alpha_d-1 & 0\\
			\beta_1+1 & \beta_2+1 & \cdots & \beta_d+1 & 0
		\end{matrix}\right)_{d+1}
        =
        \left(\begin{matrix}
		\delta_1 & \delta_2 & \cdots & \delta_{d'}\\
		\gamma_1 & \gamma_2 & \cdots & \gamma_{d'}
		\end{matrix}\right)_{d'}.
		\]
		On the one hand, it is easy to see that $d'=d+1\ge 2$ and
        \[
        \delta_i-\gamma_i=\alpha_i-\beta_i-2\ge0
        \qquad (1\le i\le d'-1).
        \]
        On the other hand,
        \[
        \delta_{d'}-\gamma_{d'}=0.
        \]
        Thus
        \[
        t'=\min\{\delta_i-\gamma_i:1\le i\le d'\}=0,
        \qquad k'=d'\ge2,
        \]
        and $\gamma_{k'}=0$. In addition,
        \[
        r(\overline{\mu})=\delta_1-\gamma_1=\alpha_1-\beta_1-2\le1
        \]
        and
        \[
        |\overline{\mu}|=|\overline{\lambda}|+1=n-1.
        \]
        Thus $\overline{\mu}\in\mathcal{N}^1(\le1,n-1)$.

		Conversely, given
		\[
		\overline{\mu}=\left(\begin{matrix}
			\delta_1 & \delta_2 & \cdots & \delta_{d'-1} & \delta_{d'}\\
			\gamma_1 & \gamma_2 & \cdots & \gamma_{d'-1} & \gamma_{d'}
		\end{matrix}\right)_{d'}\in \mathcal{N}^1(\le 1,n-1),
		\]
		we know that $t'=0$, $k'\ge2$, and $\gamma_{k'}=0$. Since the bottom row of a Frobenius symbol is strictly decreasing, if $k'<d'$, then
        \[
        0=\gamma_{k'}>\gamma_{k'+1}\ge0,
        \]
        a contradiction. Thus $k'=d'\ge 2$, and hence $\gamma_{d'}=0$. Since
        \[
        0=t'=\delta_{d'}-\gamma_{d'},
        \]
        we also obtain $\delta_{d'}=0$. Define
		\begin{equation*}
		\overline{\lambda}:=\zeta_1^{-1}(\overline{\mu})
        =
        \left(\begin{matrix}
			\delta_1+1 & \delta_2+1 & \cdots & \delta_{d'-1}+1\\
			\gamma_1-1 & \gamma_2-1 & \cdots & \gamma_{d'-1}-1
		\end{matrix}\right)_{d'-1}
		=
        \left(\begin{matrix}
			\alpha_1 & \alpha_2 & \cdots & \alpha_d\\
			\beta_1 & \beta_2 & \cdots & \beta_d
		\end{matrix}\right)_{d}.
		\end{equation*}
        Since $\gamma_{d'}=0$ and the bottom row is strictly decreasing, we have $\gamma_i\ge1$ for $1\le i\le d'-1$. Hence $\overline{\lambda}$ is well-defined. Moreover,
        \[
        d=d'-1\ge 1,\qquad r(\overline{\lambda})=\delta_1-\gamma_1+2\le3,
        \]
        and
        \[
        2\le
        \min\{\delta_i-\gamma_i+2:1\le i\le d'-1\}
        =
        \min\{\alpha_i-\beta_i:1\le i\le d\}
        =t\le3.
        \]
        Also
        \[
        |\overline{\lambda}|=|\overline{\mu}|-1=n-2.
        \]
        Thus $\overline{\lambda}\in\mathcal{N}^1(\le3,n-2)$. It is straightforward to check that $\zeta_1^{-1}$ is the inverse map of $\zeta_1$. Hence $\zeta_1$ is a bijection.
	\end{proof}

	\begin{lem}\label{lem-ab2}
		There is a bijection $\zeta_2$ between $\mathcal{N}^2(\le 3,n-2)$ and $\mathcal{N}^2(\le 1,n-1)$.
	\end{lem}
	\begin{proof}
		Given 
		\[
		\overline{\lambda}=
        \left(\begin{matrix}
			\alpha_1 & \alpha_2 & \cdots & \alpha_d\\
			\beta_1 & \beta_2 & \cdots & \beta_d
		\end{matrix}\right)_{d}
        \in \mathcal{N}^2(\le 3, n-2),
		\]
		we know $k=1$, $\alpha_{1}-\beta_{1}=t\le 1$, and
        \[
        \alpha_1-\beta_1\le \alpha_i-\beta_i
        \qquad (2\le i\le d).
        \]
        Define
		\[
		\overline{\mu}=\zeta_{2}(\overline{\lambda})
        :=
        \left(\begin{matrix}
			\alpha_1 & \alpha_2 & \cdots & \alpha_d\\
			\beta_1+1 & \beta_2 & \cdots & \beta_d
		\end{matrix}\right)_d
        =
        \left(\begin{matrix}
			\delta_1 & \delta_2 & \cdots & \delta_{d'}\\
			\gamma_1 & \gamma_2 & \cdots & \gamma_{d'}
		\end{matrix}\right)_{d'}.
		\]
		Since $t\le1$, we have
        \[
        r(\overline{\mu})=\delta_1-\gamma_{1}=\alpha_1-\beta_1-1\le0.
        \]
        Moreover, $d'=d$ and
        \[
        \delta_1-\gamma_{1}
        =\alpha_1-\beta_1-1
        <\alpha_i-\beta_i
        =\delta_i-\gamma_i
        \]
        for $2\le i\le d'$. Thus $t'=t-1\le0$, $k'=1$, and $\gamma_{k'}=\gamma_1=\beta_1+1\ge1$. In addition,
        \[
        |\overline{\mu}|=|\overline{\lambda}|+1=n-1.
        \]
        Hence $\overline{\mu}\in\mathcal{N}^2(\le1,n-1)$.

		Inversely, given
		\[
		\overline{\mu}=
        \left(\begin{matrix}
			\delta_1 & \delta_2 & \cdots & \delta_{d'}\\
			\gamma_1 & \gamma_2 & \cdots & \gamma_{d'}
		\end{matrix}\right)_{d'}
        \in \mathcal{N}^2(\le 1,n-1),
		\]
		we know $t'\le0$, $\gamma_1>0$, and $k'=1$. Since $k'$ is the largest index at which the minimum is attained, we have
        \[
        \delta_1-\gamma_1<\delta_i-\gamma_i
        \qquad (2\le i\le d').
        \]
        Define
		\begin{equation*}
			\overline{\lambda}:=\zeta_2^{-1}(\overline{\mu})
            =
            \left(\begin{matrix}
				\delta_1 & \delta_2 & \cdots & \delta_{d'}\\
				\gamma_1-1 & \gamma_2 & \cdots & \gamma_{d'}
			\end{matrix}\right)_{d'}
			=
            \left(\begin{matrix}
				\alpha_1 & \alpha_2 & \cdots & \alpha_d\\
				\beta_1 & \beta_2 & \cdots & \beta_d
			\end{matrix}\right)_{d}.
		\end{equation*}
        If $d'=1$, the Frobenius symbol is well-defined since $\gamma_1>0$. If $d'\ge2$, then
        \[
        \delta_2-\gamma_2>\delta_1-\gamma_1,
        \]
        and therefore
        \[
        \gamma_1-\gamma_2>\delta_1-\delta_2\ge1.
        \]
        Hence $\gamma_1-\gamma_2\ge2$, $\gamma_1-1>\gamma_2$ and  $\overline{\lambda}$ is well-defined.

        Moreover, for $2\le i\le d$,
        \[
        \alpha_1-\beta_1=\delta_1-\gamma_1+1\le\delta_i-\gamma_i=\alpha_i-\beta_i.
        \]
        Hence $t=t'+1\le1$ and $k=1$. In addition,
        \[
        r(\overline{\lambda})=\alpha_1-\beta_1=\delta_1-\gamma_1+1\le1
        \]
        and
        \[
        |\overline{\lambda}|=|\overline{\mu}|-1=n-2.
        \]
        Thus $\overline{\lambda}\in\mathcal{N}^2(\le3,n-2)$. It is easy to see that $\zeta_2^{-1}$ is the inverse map of $\zeta_2$, and hence $\zeta_2$ is a bijection.
	\end{proof}

	\begin{lem}\label{lem-ab3}
		There is a bijection $\zeta_3$ between $\mathcal{N}^3(\le 3,n-2)$ and $\mathcal{N}^3(\le 1,n-1)$.
	\end{lem}
	\begin{proof}
		Given 
		\[
		\overline{\lambda}=
        \left(\begin{matrix}
			\alpha_1 & \alpha_2 & \cdots & \alpha_d\\
			\beta_1 & \beta_2 & \cdots & \beta_d
		\end{matrix}\right)_{d}
        \in \mathcal{N}^3(\le 3, n-2),
		\]
		from the definition of $\mathcal{N}^3(\le3,n-2)$, we know that $k\ge2$. From the choice of $k$, we have
        \[
        \alpha_i-\beta_i>t\quad (1\le i\le k-1),
        \qquad
        \alpha_i-\beta_i\ge t\quad (k+1\le i\le d).
        \]
        We define $\zeta_3$ as follows:
		\[
        \overline{\mu}=\zeta_3(\overline{\lambda})
        :=
        \left(\begin{matrix}
			\alpha_1-1 & \cdots & \alpha_{k-1}-1 & \alpha_k & \alpha_{k+1} & \cdots & \alpha_d\\
			\beta_1+1 & \cdots & \beta_{k-1}+1 & \beta_k+1 & \beta_{k+1} & \cdots & \beta_d
		\end{matrix}\right)_{d}
        =
        \left(\begin{matrix}
			\delta_1 & \delta_2 & \cdots & \delta_{d'}\\
			\gamma_1 & \gamma_2 & \cdots & \gamma_{d'}
		\end{matrix}\right)_{d'}.
		\]
        Since
        \[
        \alpha_{k-1}-\beta_{k-1}>\alpha_k-\beta_k,
        \]
        we have
        \[
        \alpha_{k-1}>\alpha_k+(\beta_{k-1}-\beta_k)\ge\alpha_k+1.
        \]
        Thus $\alpha_{k-1}-1>\alpha_k$, and $\overline{\mu}$ is well-defined. It is easy to see that $d'=d$. We proceed to verify that $\overline{\mu}\in\mathcal{N}^3(\le1,n-1)$. On the one hand,
        \[
        \delta_i-\gamma_i=\alpha_i-\beta_i-2\ge t-1
        \qquad (1\le i\le k-1),
        \]
        and
        \[
        \delta_k-\gamma_k=t-1.
        \]
        On the other hand,
        \[
        \delta_i-\gamma_i=\alpha_i-\beta_i\ge t\qquad (k+1\le i\le d').
        \]
        Thus $t'=t-1\le0$ and
        \begin{equation}\label{eq-kk'1}
            k'=k\ge 2.
        \end{equation}
        Also
        \[
        \gamma_{k'}=\beta_k+1\ge1.
        \]
        Moreover,
        \[
        r(\overline{\mu})=\delta_1-\gamma_1=\alpha_1-\beta_1-2\le1
        \]
        and
        \[
        |\overline{\mu}|=|\overline{\lambda}|+1=n-1.
        \]
        Thus $\overline{\mu}\in\mathcal{N}^3(\le1,n-1)$.

		Conversely, given
		\[
		\overline{\mu}=
        \left(\begin{matrix}
			\delta_1 & \delta_2 & \cdots & \delta_{d'}\\
			\gamma_1 & \gamma_2 & \cdots & \gamma_{d'}
		\end{matrix}\right)_{d'}
        \in \mathcal{N}^3(\le 1,n-1),
		\]
		from the definition of $\mathcal{N}^3(\le1,n-1)$, we know that $k'\ge2$, $t'\le0$, and $\gamma_{k'}>0$. Moreover, from the choice of $k'$ we have
        \[
        \delta_i-\gamma_i\ge t'\quad (1\le i\le k'-1),
        \qquad
        \delta_i-\gamma_i>t'\quad (k'+1\le i\le d').
        \]
        Define
		\begin{equation*}
			\overline{\lambda}:=\zeta_3^{-1}(\overline{\mu})
            =
            \left(\begin{matrix}
				\delta_1+1 & \cdots & \delta_{k'-1}+1 &\delta_{k'}&\delta_{k'+1} & \cdots & \delta_{d'}\\
				\gamma_1-1 & \cdots & \gamma_{k'-1}-1 & \gamma_{k'}-1 & \gamma_{k'+1} & \cdots & \gamma_{d'}
			\end{matrix}\right)_{d'}
			=
            \left(\begin{matrix}
				\alpha_1 & \alpha_2 & \cdots & \alpha_d\\
				\beta_1 & \beta_2 & \cdots & \beta_d
			\end{matrix}\right)_{d}.
		\end{equation*}
        Since $\gamma_{k'}>0$, all entries $\gamma_i-1$ for $i\le k'$ are nonnegative. If $k'<d'$, then
        \[
        \delta_{k'+1}-\gamma_{k'+1}>\delta_{k'}-\gamma_{k'},
        \]
        and
        \[
        \gamma_{k'}-\gamma_{k'+1}>\delta_{k'}-\delta_{k'+1}\ge1.
        \]
        Therefore $\gamma_{k'}-\gamma_{k'+1}\ge2$, and hence $\gamma_{k'}-1>\gamma_{k'+1}$ and $\overline{\lambda}$ is well-defined.
        If $k'=d'$, it is also clear that $\overline{\lambda}$ is well-defined.

        On the one hand, for $1\le i\le k'-1$ we know
        \[
        \alpha_i-\beta_i=\delta_i-\gamma_i+2\ge t'+2,
        \]
        and
        \[
        \alpha_{k'}-\beta_{k'}=\delta_{k'}-\gamma_{k'}+1=t'+1.
        \]
        On the other hand, for $k'+1\le i\le d$ we have
        \[
        \alpha_i-\beta_i=\delta_i-\gamma_i\ge t'+1.
        \]
        Thus $t=t'+1\le1$ and
        \begin{equation}\label{eq-kk'2}
            k=k'\ge 2.
        \end{equation}
        In addition,
        \[
        |\overline{\lambda}|=|\overline{\mu}|-1=n-2
        \]
        and
        \[
        r(\overline{\lambda})=\delta_1+1-(\gamma_1-1)=\delta_1-\gamma_1+2\le3.
        \]
        Thus $\overline{\lambda}\in\mathcal{N}^3(\le3,n-2)$. From \eqref{eq-kk'1} and \eqref{eq-kk'2}, the index $k'$ in the inverse map $\zeta_3^{-1}$ coincides with the index $k$ in the map $\zeta_3$. Hence $\zeta_3^{-1}$ is the inverse  of $\zeta_3$, and $\zeta_3$ is a bijection.
	\end{proof}

{\noindent \it Proof of Lemma \ref{lem-ineq-m+1m}.}
For $m\ge1$, the result follows from Lemma \ref{lem-mge1}. It remains to consider $m=0$.

For $n\ge3$, Lemmas \ref{lem-ab1}--\ref{lem-ab3} give bijections from $\mathcal{N}^i(\le3,n-2)$ onto $\mathcal{N}^i(\le1,n-1)$ for $1\le i\le3$. Since these subsets are pairwise disjoint, we obtain an injection from $\mathcal{N}(\le3,n-2)$ to $\mathcal{N}(\le1,n-1)$. Together with \eqref{lem-ABtos}, we deduce
\[
s(1,n+1)\le s(0,n).
\]
The cases $n=0,1,2$ are checked directly, so \eqref{eq-s1} holds for all $n\ge0$ when $m=0$.

We now consider strictness. The values for $0\le n\le8$ can be checked directly:
\[
\begin{array}{c|ccccccccc}
n&0&1&2&3&4&5&6&7&8\\ \hline
s(1,n+1)&0&0&1&1&2&3&5&6&10\\
s(0,n)&0&1&1&2&2&4&5&8&10
\end{array}
\]
Thus the inequality is strict for $n=1,3,5,7$ and is an equality for $n=0,2,4,6,8$.

For $n\ge9$, we show that $\mathcal{N}^4(\le1,n-1)$ is nonempty. If $n$ is odd, let
\[
a=\frac{n-1}{2}\ge4,\qquad
\overline{\mu}=(a,3,1^{a-3}).
\]
Then $|\overline{\mu}|=n-1$, $r(\overline{\mu})=1$, and its Frobenius symbol is
\[
\left(\begin{matrix}
a-1&1\\
a-2&0
\end{matrix}\right)_2.
\]
Hence $t'=1$, so $\overline{\mu}\in\mathcal{N}^4(\le1,n-1)$.

If $n$ is even, then $n\ge10$. Let
\[
a=\frac{n-2}{2}\ge4,\qquad
\overline{\mu}=(a,4,1^{a-3}).
\]
Then $|\overline{\mu}|=n-1$, $r(\overline{\mu})=1$, and its Frobenius symbol is
\[
\left(\begin{matrix}
a-1&2\\
a-2&0
\end{matrix}\right)_2.
\]
Again $t'=1$, and hence $\overline{\mu}\in\mathcal{N}^4(\le1,n-1)$. This completes the proof of Lemma \ref{lem-ineq-m+1m}.
\qed

{\noindent\it Proof of Theorem \ref{thm-main}.}
If $m\equiv n\pmod2$, then the two terms in \eqref{eq-main-ineq} vanish by Theorem \ref{thm-oddunitosmn}, so the first inequality holds. For $m\ge1$, the two terms in \eqref{eq-main-ineq2} also vanish, so the second inequality holds. Suppose now that $m\not\equiv n\pmod2$ and set
\[
N=\frac{n+m+1}{2}.
\]
Then Theorem \ref{thm-oddunitosmn} gives
\[
\ou^*(m,n)=s(m,N),\qquad
\ou^*(m+1,n+1)=s(m+1,N+1),
\]
and, for $m\ge1$,
\[
\ou^*(m-1,n+1)=s(m-1,N).
\]
Thus Lemma \ref{lem-ineq-m+1m} gives \eqref{eq-main-ineq}, and, for $m\ge1$, Lemma \ref{lem-ineq-mm-1} gives \eqref{eq-main-ineq2}.

For the inequality in \eqref{eq-main-ineq2}, Lemma \ref{lem-ineq-mm-1} shows that it is strict whenever
\[
N\ge {m+1\choose2},
\]
which is equivalent to
\[
n\ge m^2-1.
\]
For the inequality in \eqref{eq-main-ineq} with $m\ge1$, Lemma \ref{lem-mge1} shows that it is strict whenever
\[
N\ge {m+2\choose2},
\]
which is equivalent to
\[
n\ge(m+1)^2.
\]
When $m=0$, we have $N=(n+1)/2$. By the $m=0$ case of Lemma \ref{lem-ineq-m+1m}, the first inequality is strict for
\[
n=1,5,9,13
\]
and for every odd $n\ge17$, and it is an equality for $n=3,7,11,15$. This proves Theorem \ref{thm-main}.
\qed 

{\noindent\it Proof of Corollary \ref{cor-asy}.}
For any $\lambda\in S_{m,n}$, remove one copy of each of the parts $1,\ldots,m+1$. The resulting partition has weight
\[
n-{m+2\choose2}
\]
and rank at most $2m+1$. Conversely, adding one copy of each of the parts $1,\ldots,m+1$ to any partition of $n-{m+2\choose2}$ with rank at most $2m+1$ produces a partition in $S_{m,n}$. Hence
\[
s(m,n)=N\left(\le 2m+1,n-{m+2\choose2}\right).
\]
By Theorem \ref{thm-oddunitosmn}, for $m\not\equiv n\pmod2$, we therefore have
\begin{equation}
  \ou^*(m,n)
  =s\left(m,\frac{n+m+1}{2}\right)
  =
  N\left(\le 2m+1,\frac{n+m+1}{2}-{m+2\choose2}\right).
\end{equation}
For fixed $m$, it follows from \cite[Theorem 1.1]{Mao} that
\[
N\left(\le 2m+1,\frac{n+m+1}{2}-{m+2\choose2}\right)
\sim \frac{e^{\pi \sqrt{\frac{n}{3}}}}{4\sqrt{3}n}
\sim \frac{1}{2}p\left(\left\lfloor\frac{n}{2}\right\rfloor\right).
\]
Thus
\begin{equation}
     \ou^*(m,n) \sim \frac{e^{\pi \sqrt{\frac{n}{3}}}}{4\sqrt{3}n}
  \sim \frac{1}{2}p\left(\left\lfloor\frac{n}{2}\right\rfloor\right).
\end{equation}
\qed

\section{Proof of Theorem \ref{thm-mathcalBS}}
\label{sec-mathcalBS}

In this section, we prove Theorem \ref{thm-mathcalBS}, which plays a crucial role in the proof of Theorems \ref{thm-xostrict} and \ref{thm-vostrict}.

{\noindent \it Proof of Theorem \ref{thm-mathcalBS}. }
If $\mathcal{B}_S(m+2,N)=\emptyset$, the inequality holds trivially. We therefore assume that $\mathcal{B}_S(m+2,N)\ne\emptyset$. For $(\alpha,\beta)\in\mathcal{B}_S(m+2,N)$, let $f_j, g_j$ denote the multiplicities of the part $j$ in $\alpha$ and $\beta$, respectively. In other words, $\alpha=(1^{f_1},2^{f_2},\ldots)$ and $\beta=(1^{g_1},2^{g_2},\ldots)$ where $f_j,g_j\ge 0$, $\ell(\alpha)-\ell(\beta)=m+2$ and $|\alpha|+|\beta|=N$. From the definition of $\mathcal{B}_{S}(m+2,N)$, we know
	\begin{equation}\label{eq-length-difference}
		\sum_{j=1}^{N}(f_j-g_j)=m+2.
	\end{equation}
	For $1\le j\le N$, define
	\begin{equation}\label{eq-Hj}
		H_j:=\sum_{k=1}^{j-1}(f_k-g_k)+f_j.
	\end{equation}
	Let
	\[
	t:=\max_{1\le j\le N}H_j
	\]
	and $i$ be the smallest index such that $H_i=t$.
	Define $\phi(\alpha,\beta)=(\gamma,\delta)$ where
	\[
	\gamma=(1^{f_1},\ldots,(i-1)^{f_{i-1}},(i)^{f_i-1},(i+1)^{f_{i+1}},\ldots)
	\]
	and
	\[
	\delta=(1^{g_1},\ldots,(i-1)^{g_{i-1}},(i)^{g_i+1},(i+1)^{g_{i+1}},\ldots).
	\]
	On the one hand, we show $\gamma$ is well-defined, which means we need to verify $f_i\ge 1$. We consider the following two cases.
	
	Case 1: If $i=1$, then by \eqref{eq-length-difference} we know
    \[f_1=H_1\ge H_{N}=\sum_{k=1}^{N-1}(f_k-g_k)+f_{N}=m+2+g_{N}\ge 2.\]
	
	Case 2: If $i\ge 2$, the minimality of $i$ gives $H_{i-1}<H_i$. From \eqref{eq-Hj}, we know $f_i>g_{i-1}\ge 0$.
	
	On the other hand, it is easy to see that 
	\[
	|\gamma|+|\delta|=|\alpha|+|\beta|=N
	\]
	and
	\[
	\ell(\gamma)-\ell(\delta)=\ell(\alpha)-\ell(\beta)-2=m.
	\]
	Thus $(\gamma,\delta)\in\mathcal{B}_S(m,N)$.
	
	To show that $\phi$ is an injection, let $\mathcal{I}(\phi)$ denote the image of $\mathcal{B}_S(m+2,N)$ under the map $\phi$, and this image has been shown to be a subset of $\mathcal{B}_S(m,N)$. We next construct a map $\psi$ from $\mathcal{I}(\phi)$ to $\mathcal{B}_S(m+2,N)$.
	Given $(\gamma,\delta)\in\mathcal{I}(\phi)$, write $\gamma=(1^{f'_1},2^{f'_2},\ldots)$ and $\delta=(1^{g'_1},2^{g'_2},\ldots)$. Define
	\begin{equation}\label{eq-Hj'}
		H'_j:=\sum_{k=1}^{j-1}(f'_k-g'_k)+f'_j.
	\end{equation}
	Let
	\[
	t':=\max_{1\le j\le N}H'_j
	\]
	and let $i'$ be the largest index such that $H'_{i'}=t'$. We define $\psi(\gamma,\delta)=(\alpha,\beta)$ where
	\[
	\alpha=(1^{f'_1},\ldots,(i'-1)^{f'_{i'-1}},(i')^{f'_{i'}+1},(i'+1)^{f'_{i'+1}}, \ldots)
	\]
	and
	\[
	\beta=(1^{g'_1},\ldots,(i'-1)^{g'_{i'-1}},(i')^{g'_{i'}-1},(i'+1)^{g'_{i'+1}},\ldots).
	\]
	We first show that $\psi$ is well-defined, which is equivalent to showing that 
    \begin{equation}\label{eq-g'ge1}
    g'_{i'}\ge1.
    \end{equation}
    There are two cases. 
	
	Case 1. If $i'<N$, then from the choice of $i'$, we have
	\[
	H'_{i'}>H'_{i'+1}.
	\]
	Note that
	\[
	H'_{i'+1}-H'_{i'}=f'_{i'+1}-g'_{i'},
	\]
	hence
	\[
	g'_{i'}>f'_{i'+1}\ge0,
	\]
	and
	\[
	g'_{i'}\ge1.
	\]
	
	Case 2. If $i'=N$, then
	\[
	t'=H'_{N}=\sum_{k=1}^{N-1}(f'_k-g'_k)+f'_{N}=m+g'_{N}.
	\]
	We claim that $t'\ge m+1$, and this yields $g'_{i'}=g'_{N}\ge 1$, as desired. In fact, since $(\gamma,\delta)\in\mathcal{I}(\phi)$, there exists $(\tilde{\alpha},\tilde{\beta})\in
	\mathcal{B}_S(m+2,N)$ such that
	\[
	(\gamma,\delta)=\phi(\tilde{\alpha},\tilde{\beta}).
	\]
	Let $t$ and $i$ be the integers determined from $(\tilde{\alpha},\tilde{\beta})$ in the definition of $\phi$. By the construction of $\phi$, we have
	\begin{equation}\label{eq-H'}
		H'_j=
		\begin{cases}
			H_j, & j<i,\\
			H_i-1=t-1, & j=i,\\
			H_j-2, & j>i.
		\end{cases}
	\end{equation}
	In particular, we have
	\begin{equation}\label{eq-t't-11}
		t'\ge H'_i=t-1.
	\end{equation}
	Moreover, from the choice of $t$ in $\phi$ we know
	\begin{equation}\label{eq-t'2}
		t\ge H_{N}=m+2+g_{N}\ge m+2.
	\end{equation}
	From \eqref{eq-t't-11} and \eqref{eq-t'2}, we have \[
	t'\ge m+1.
	\]
	This proves our claim.
	Thus in either case, $g'_{i'}\ge1$, and $\beta$ is well-defined.
	
	Note that
	\[
	|\alpha|+|\beta|=|\gamma|+|\delta|=N,
	\]
	and
	\[
	\ell(\alpha)-\ell(\beta)=\ell(\gamma)-\ell(\delta)+2=m+2.
	\]
	Thus
	\[
	(\alpha,\beta)\in\mathcal{B}_S(m+2,N).
	\]
	It remains to show that for any $(\alpha, \beta)\in\mathcal{B}_S(m+2,N)$,  we have $\psi(\phi(\alpha, \beta))=(\alpha, \beta)$. From the construction of $\phi$ and $\psi$, it is sufficient to show that the index $i$ in $\phi(\alpha,\beta)$ coincides with the index $i'$ in $\psi(\phi(\alpha,\beta))$. Define $H_j$ as  in \eqref{eq-Hj} and define $H'_j$ as in \eqref{eq-Hj'}. From \eqref{eq-H'} and the choice of $i$, we have when $j<i$, 
	\begin{equation}\label{eq-hh1}
		H'_j=H_j<H_i=t.
	\end{equation}
	Moreover, 
	\begin{equation}\label{eq-hh2}
		H'_i=H_i-1=t-1. 
	\end{equation}
	Furthermore, when $j>i$, we see that
	\begin{equation}\label{eq-hh3}
		H'_j=H_j-2\le t-2.
	\end{equation}
	From \eqref{eq-hh1}, \eqref{eq-hh2} and \eqref{eq-hh3}, we deduce that $t'=t-1$ and $i$ is the maximum integer $j$ such that $H'_{j}=t'$, which yields $i'=i$, as desired. \qed
	

\section{Proof of Theorem \ref{thm-xostrict}}
\label{sec-xo}

This section is devoted to proving  $\ou(m,n)>\ou(m+2,n)$ whenever $m,n\ge 0$ and $\ou(m,n)\ne 0$. To this end, we first define the set $\mathcal{A}_r(m,N)$, and we find the relation between $\ou(m,n)$ and $\mathcal{A}_r(m,N)$ as in Lemma \ref{lem-outoA}. 

Given an integer \(r\ge 0\), let \(\mathcal{XO}_r(m,n)\) denote the set of
odd unimodal sequences of weight \(n\), rank \(m\), and peak \(2r+1\).

Since the peak of a unimodal sequence need not be unique, we distinguish one of the maximal terms as the peak by overlining it. With this convention, the rank of the sequence is uniquely determined. As an illustration, the odd unimodal sequence
\[
(1,3,5,5,5,3,3,3)
\]
has three possible choices for the peak. More precisely, $(1,3,\overline{5},5,5,3,3,3)\in \mathcal{XO}_{2}(3,28)$, $(1,3,5,\overline{5},5,3,3,3)\in \mathcal{XO}_{2}(1,28)$, and $(1,3,5,5,\overline{5},3,3,3)\in \mathcal{XO}_{2}(-1,28)$.
We now translate such sequences into ordered pairs of odd partitions.

Given integers $r,m,N\ge 0$, let $\mathcal{A}_r(m,N)$ be the set of
ordered pairs of odd partitions $(\alpha,\beta)$ such that all parts
of both $\alpha$ and $\beta$ are at most $2r+1$, $\ell(\alpha)-\ell(\beta)=m$, and $|\alpha|+|\beta|=N$.
Clearly, \(\mathcal{A}_r(m,N)\ne\emptyset\) only if $N\ge m$ and $N\equiv m\pmod 2$.

We begin with the following correspondence.

\begin{lem}\label{lem-outoA}
For $m,n\ge 0$, 
\begin{equation}\label{eq-outoA}
\ou(m,n)=\sum_{r=0}^{\lfloor (n-1)/2\rfloor}\#\mathcal{A}_r(m,n-2r-1).
\end{equation}
\end{lem}

\begin{proof}
Let
\[
(a_1,\ldots,a_k,2r+1,a_{k+1},\ldots,a_{2k+m})
\]
be an odd unimodal sequence counted by $\ou(m,n)$ with peak $2r+1$. That is,
\[
a_1\le a_2\le\cdots\le a_k\le 2r+1
\ge a_{k+1}\ge\cdots\ge a_{2k+m},
\]
where all $a_i$ are odd and
\begin{equation}\label{eq-0922}
   \sum_{i=1}^{2k+m}a_i+2r+1=n. 
\end{equation}
After removing the peak $2r+1$, write the parts on the right of the
peak as the odd partition
\[
\alpha=(a_{k+1},a_{k+2},\ldots,a_{2k+m}),
\]
and write the parts on the left of the peak, in decreasing order, as
\[
\beta=(a_k,a_{k-1},\ldots,a_1).
\]
Since the right side contains
$k+m$ parts and the left side contains $k$ parts, we have $\ell(\alpha)-\ell(\beta)=m$.
Moreover, by \eqref{eq-0922}
\[
|\alpha|+|\beta|=n-(2r+1).
\]
Hence
\[
(\alpha,\beta)\in \mathcal{A}_r(m,n-2r-1).
\]
Conversely, given
$(\alpha,\beta)\in\mathcal{A}_r(m,n-2r-1)$, assume $\alpha=(\alpha_1,\ldots,\alpha_{k+m})$ and 
$\beta=(\beta_1,\ldots,\beta_k)$, and define the odd unimodal sequence $A$ as
\[A=(\beta_k,\beta_{k-1},\ldots,\beta_1,2r+1,\alpha_1,\alpha_2,\ldots,\alpha_{k+m}).\]
From the definition of $\mathcal{A}_r(m,n-2r-1)$, it is easy to see that $A$ is an odd unimodal sequence of weight $n$, peak $2r+1$ and rank $m$. Moreover, the two constructions are clearly inverse to each other. Summing over all possible odd peaks $2r+1\le n$ gives \eqref{eq-outoA}.
\end{proof}


We are now in a position to prove Theorem \ref{thm-xostrict}.

\begin{proof}[Proof of Theorem \ref{thm-xostrict}.]
By letting $S=\{1,3,\ldots, 2r+1\}$ in Theorem \ref{thm-mathcalBS} for every
$0\le r\le \lfloor(n-1)/2\rfloor$, we have
\[
\#\mathcal{A}_r(m,n-2r-1)\ge \#\mathcal{A}_r(m+2,n-2r-1).
\]
Therefore, by \eqref{eq-outoA} we deduce
\[
\ou(m,n)\ge \ou(m+2,n).
\]

It remains to prove that the inequality is strict. Since
$\ou(m,n)\ne 0$, there exists an odd unimodal sequence of weight $n$
and rank $m$. From the definition of an odd unimodal sequence we know that $n\ge m+1$ and $n\equiv m+1\pmod 2$. Let
\[
r_0:=\frac{n-m-1}{2}
\]
be a nonnegative integer. For this $r_0$, we know $n-(2r_0+1)=m$. Now it is easy to see  that $((1^m),\emptyset)\in \mathcal{A}_{r_0}(m,m)$, and $\#\mathcal{A}_{r_0}(m,m)\ge 1$. However, $\mathcal{A}_{r_0}(m+2,m)=\emptyset$, since
$(\alpha,\beta)\in\mathcal{A}_{r_0}(m+2,m)$ requires that
\[
m=|\alpha|+|\beta|\ge\ell(\alpha)+\ell(\beta)\ge\ell(\alpha)-\ell(\beta)=m+2,
\]
which is a contradiction. Thus the $r_0$-th summand in
\eqref{eq-outoA} is strictly larger for rank $m$ than for rank $m+2$,
while all the other summands are no smaller. Consequently, we deduce \eqref{eq-thmxostrict}.
\end{proof}

\section{Proof of Theorem \ref{thm-vostrict}.}\label{sec-VO}

In this section, we prove \eqref{eq-thmvostrict} whenever $m,n\ge 0$ and $\VO(m,n)\ne 0$. For an integer $s\ge 0$, let $\mathcal{VO}_s(m,n)$ denote the set of
odd concave compositions of weight $n$, rank $m$, and valley $2s+1$.
Then every element of $\mathcal{VO}_s(m,n)$ can be written as
\[
(b_1,\ldots,b_k,2s+1,b_{k+1},\ldots,b_{2k+m}),
\]
where all $b_i$ are odd and
\[
b_1\ge b_2\ge\cdots\ge b_k\ge 2s+1
\le b_{k+1}\le\cdots\le b_{2k+m}.
\]
For integers $s,m,N\ge 0$, let $\mathcal{C}_s(m,N)$ denote the set of odd partition pairs $(\alpha,\beta)$ such that every part
of $\alpha$ and $\beta$ is at least $2s+1$, and
\[
\ell(\alpha)-\ell(\beta)=m,\qquad |\alpha|+|\beta|=N.
\]

We first establish the following correspondence between $\mathcal{VO}_s(m,n)$ and $\mathcal{C}_s(m,n-2s-1)$.

\begin{lem}\label{lem-votoC}
For all integers $m,n\ge0$ and $0\le s\le\lfloor(n-1)/2\rfloor$, there is a one-to-one correspondence between $\mathcal{VO}_s(m,n)$ and $\mathcal{C}_s(m,n-2s-1)$. Consequently,
\begin{equation}\label{eq-votoC}
\VO(m,n)=\sum_{s=0}^{\lfloor (n-1)/2\rfloor}\#\mathcal{C}_s(m,n-2s-1).
\end{equation}
\end{lem}

\begin{proof}
Let
\[
(b_1,\ldots,b_k,2s+1,b_{k+1},\ldots,b_{2k+m})\in\mathcal{VO}_s(m,n).
\]
After removing the valley $2s+1$,  write the parts on the right of the valley in weakly decreasing order as 
\[
\alpha=(b_{2k+m}, \ldots, b_{k+1})
\]
and write the parts on the left of the valley as the odd partition 
\[\beta=(b_{1}, \ldots, b_{k}).\]
Since all the remaining parts are at
least $2s+1$, every part of $\alpha$ and $\beta$ is at least $2s+1$.
Moreover,
\[
\ell(\alpha)-\ell(\beta)=(k+m)-k=m
\]
and
\[
|\alpha|+|\beta|=n-(2s+1).
\]
We deduce
\[
(\alpha,\beta)\in\mathcal{C}_s(m,n-2s-1).
\]

Conversely, given
$(\alpha,\beta)\in\mathcal{C}_s(m,n-2s-1)$, arrange the parts of
$\beta$ in weakly decreasing order, insert the part $2s+1$, and then
arrange the parts of $\alpha$ in weakly increasing order. Since all
parts of $\alpha$ and $\beta$ are at least $2s+1$, this produces an
odd concave composition of weight $n$, rank $m$, and valley $2s+1$.
The two constructions are inverse to each other. Summing over all possible valleys $2s+1\le n$ yields \eqref{eq-votoC}.
\end{proof}

We conclude this paper by proving Theorem \ref{thm-vostrict}.

\begin{proof}[Proof of Theorem \ref{thm-vostrict}]
Letting $S=\{2s+1, 2s+3, \ldots\}$ in Theorem \ref{thm-mathcalBS}, we obtain for every
$0\le s\le\lfloor(n-1)/2\rfloor$,
\[
\#\mathcal{C}_s(m,n-2s-1)\ge\#\mathcal{C}_s(m+2,n-2s-1).
\]
Therefore, by \eqref{eq-votoC} we deduce
\[
\VO(m,n)\ge\VO(m+2,n).
\]

It remains to show that at least one of the above inequalities is
strict. Since $\VO(m,n)\ne0$, there exists an odd concave composition
of weight $n$ and rank $m$. If it has $k$ parts to the left of the
valley, then it has $k+m$ parts to the right, and hence it contains
$2k+m+1$ odd parts in total. Consequently, we know
\begin{equation}\label{eq-VO-parity}
n\equiv m+1\pmod 2
\end{equation}
and
\begin{equation}\label{eq-VO-lowerbound}
n\ge m+1.
\end{equation}

We consider the following two cases.

\noindent
\textbf{Case 1. $m=0$.}
By \eqref{eq-VO-parity}, $n$ is odd. Set
\[s_0=\frac{n-1}{2}.
\]
Then $n-(2s_0+1)=0$. Clearly, $(\emptyset,\emptyset)\in\mathcal{C}_{s_0}(0,0)$, whereas $\mathcal{C}_{s_0}(2,0)=\emptyset$. Thus
\[\#\mathcal{C}_{s_0}(0,0)>\#\mathcal{C}_{s_0}(2,0).
\]
Hence the sum in \eqref{eq-votoC} strictly holds for $m=0$.

\noindent
\textbf{Case 2. $m\ge1$.}
By \eqref{eq-VO-parity} and \eqref{eq-VO-lowerbound}, we know
\[q:=\frac{n-m-1}{2}
\]
is a nonnegative integer.  We consider the case when $s=0$. Since
\[n-1=m+2q,
\]
let $\gamma=(2q+1,1^{m-1})$ and $\delta=\emptyset$. Then $\gamma$ is an odd partition with
\[|\gamma|+|\delta|=(2q+1)+(m-1)=m+2q=n-1,
\]
and 
\[
\ell(\gamma)-\ell(\delta)=m.
\]
Thus we deduce
\[
(\gamma,\delta)\in\mathcal{C}_0(m,n-1).
\]

We next show that
\[
(\gamma,\delta)\notin
\mathcal{I}(\phi).
\]
Indeed, \eqref{eq-g'ge1} implies that for $(\gamma',\delta')\in\mathcal{I}(\phi)$, we have $g'_{i^*}\ge1$, where  $g'_{i^*}$ denotes the number of appearances of $i^*$ in $\delta'$, and
\[i^*=\max\left\{j:H'_j=\max_\ell H'_\ell\right\}.
\]

However, the $\delta$ constructed above is $\emptyset$, which contradicts  $g'_{i^*}\ge1$. Thus we know
\[
(\gamma,\delta)\notin\mathcal{I}(\phi),
\]
and
\[
\#\mathcal{C}_0(m,n-1)>\#\mathcal{C}_0(m+2,n-1).
\]
Consequently,
\[
\VO(m,n)>\VO(m+2,n).
\]
\end{proof}

\noindent{\bf Acknowledgments.}   This work was supported by the National Science Foundation of China grant 12171336. The first author was also sponsored by the Doctoral Elite Cultivation Program of the School of Mathematics and Statistics, Northwestern Polytechnical University(Grant No.202603).

\end{document}